\documentclass[preprint,11pt]{amsart}
\usepackage{amsmath, amssymb, amsthm}
\usepackage{graphicx}
\usepackage{geometry}
\usepackage{setspace}
\usepackage[numbers, sort&compress]{natbib}
\usepackage{hyperref}

\usepackage{amsfonts,mathrsfs}
\usepackage{txfonts}
\usepackage{pdfsync}

\newtheorem{definition}{Definition}[section]
\newtheorem{theorem}{Theorem}[section]
\newtheorem{lemma}{Lemma}[section]
\newtheorem{corollary}{Corollary}[section]
\newtheorem{proposition}{Proposition}[section]

\newtheorem{remark}{Remark}[section]

\numberwithin{equation}{section}

\makeatletter
\@addtoreset{equation}{section}
\makeatother

\begin{document}

\title{Liouville-type theorems on Ricci-harmonic metrics}

\author{Jiarui Chen}\address{Jiarui Chen, College of Mathematics and Statistics, Northwest Normal University and Gansu Provincial Research Center for Basic Disciplines of Mathematics and Statistics, Lanzhou 730070, P.R.China}\email{jiaruichen@nwnu.edu.cn}

\author{Yulong Jia}\address{Yulong Jia, College of Mathematics and Statistics, Northwest Normal University, Lanzhou 730070, P.R.China}\email{202521151941@nwnu.edu.cn}

\author{Xuliang Luo$^{\ast}$}\address{Xuliang Luo, School of Mathematics and Statistics, Wuhan University, Wuhan 430072, P.R.China}\email{xul.luo@whu.edu.cn}

\thanks{This work is supported by the National Natural Science Foundation of China (Grant Nos. 12331002, 12531002), the Funds for Innovative Fundamental Research Group Project of Gansu Province (No. 24JRRA778), and the Project of Northwest Normal University (No. 20240010).}

\begin{abstract}
In this paper, we establish Liouville-type theorems for gradient Ricci-harmonic solitons and $\tau$-quasi Ricci-harmonic manifolds under suitable $L^p$ integrability  assumptions. As applications, we also derive several topological properties and  rigidity results for such manifolds.
\end{abstract}


\maketitle

{\small
\vskip12pt\noindent
{\bf Declarations:}

\noindent
Data transparency:
We make sure that all data and materials support their published claims and comply with field standards.

\noindent
Conflicts of interest:
On behalf of all authors, the corresponding author states that there is no conflict of interest.
}
\vskip12pt\vskip12pt

\section{Introduction}

The classical Liouville theorem states that every bounded holomorphic function on the complex plane must be constant. In 1975, Yau \cite{MR431040} extended this result to harmonic functions on complete Riemannian manifolds, proving that any positive (or bounded) harmonic function on complete Riemannian manifold with nonnegative Ricci curvature is constant. Subsequently, in 1976, Yau \cite{Yau} further established an $L^{p}$ Liouville-type theorem under integrability conditions, showing that any harmonic function $u$ with $\nabla u\in L^{p} (p>1)$ on complete Riemannian manifold with nonnegative Ricci curvature must be constant. Recent years, analogous Liouville-type theorems have been extensively studied in the setting of geometric flows and soliton structures, including V-harmonic map heat flow \cite{ChenQiu2023,ChenQiu2012}, Ricci solitons \cite{munteanu2013gradient,munteanu2014holomorphic,mai2024liouville,luo2025lp}, and so on. In particular, gradient Ricci solitons, as the self-similar solutions to Ricci flow, have attracted considerable attention. Gradient shrinking and steady Ricci solitons are known to share many analytic and geometric properties with complete Riemannian manifolds of nonnegative Ricci curvature. It is therefore natural to ask whether Yau's Liouville theorems continue to hold on gradient Ricci solitons.

For gradient shrinking Ricci solitons, Munteanu and Wang \cite{munteanu2014holomorphic} proved that any bounded holomorphic function on a gradient shrinking K$\ddot{\rm a}$hler Ricci soliton is constant. Mai and Ou \cite{mai2024liouville} extended this result to bounded harmonic function, proving that such function on a gradient shrinking Ricci soliton with constant scalar curvature is constant. Under integrability conditions, Munteanu and Sesum \cite{munteanu2013gradient} showed that any harmonic function $u$ satisfying $\nabla u\in L^2(M)$ on a gradient shrinking K$\ddot{\rm a}$hler Ricci soliton must be constant. More recently, Luo \cite{luo2025lp} further generalized this result and obtained that any pluriharmonic function with $\nabla u\in L^p(M)$ $(1<p\leq2)$ on a gradient shrinking K$\ddot{\rm a}$hler Ricci soliton is necessarily constant.

For gradient steady Ricci solitons, Dung, Le Hai and Thanh \cite{DUNG2014553} proved that any $L^p$ $(2<p<\frac{4n}{2n-1})$ harmonic function on a gradient steady Ricci soliton with at most Euclidean volume growth must be constant. Munteanu and Sesum \cite{munteanu2013gradient} proved that any harmonic function satisfying $\nabla u\in L^2(M)$ on a gradient steady Ricci soliton is also constant. More recently, Luo \cite{luo2025lp} extended this result to the K$\ddot{\rm a}$hler setting, showing that any pluriharmonic function with $\nabla u\in L^p(M)$ $(1<p\leq2)$ on a gradient steady K$\ddot{\rm a}$hler Ricci soliton must be constant.

Motivated by the above results, in this paper we establish Liouville-type theorems in the more general settings of gradient Ricci-harmonic solitons and $\tau$-quasi Ricci-harmonic manifolds. We also derive several rigidity results for such manifolds under suitable geometric assumptions.

Recall the definition of gradient Ricci-harmonic soliton as follows.
\begin{definition}
Let $(M^n,g)$ and $(N^m,h)$ be two Riemannian manifolds, $\varphi: M \rightarrow N$ a smooth map from $M$ to $N$, $\alpha$ a positive constant, $X$ a vector field and $\lambda\in \mathbb{R}$.
The tuple $(M^m,g,\phi,f)$ is called a \textbf{gradient Ricci-harmonic soliton} with respect to $\alpha$ and $\lambda$ if there exists a smooth function $f$ on $M$ such that
\begin{equation}\label{1.0}
\begin{cases}
\operatorname{Ric} + \operatorname{Hess} f - \alpha \nabla \phi \otimes \nabla \phi = \lambda g, \\
\bar{\tau}_g \phi = \langle\nabla \phi, \nabla f\rangle,
\end{cases}
\end{equation}
where $\bar{\tau}_g \phi$ denotes tension field with respect to metric g. We call $f$ the potential function. The \textit{gradient Ricci-harmonic soliton} is called \textbf{shrinking}, \textbf{steady} or \textbf{expanding} if $\lambda>0$, $\lambda=0$ or $\lambda<0$, respectively.
 \end{definition}

When $(M^m,g)$ and $(N^n,h)$ are two K$\ddot{\rm a}$hler manifolds and $\phi$ is a holomorphic map, we call $(M^m,g,\phi,f)$ a gradient K$\ddot{\rm a}$hler Ricci-harmonic soliton. When $\phi$ is constant, \eqref{1.0} reduces to the classical Ricci soliton equation. When $f$ is constant, \eqref{1.0} reduces to the harmonic-Einstein equation. Then we define $\tau$-quasi Ricci-harmonic manifolds as follows.

\begin{definition}
Let $(M^m,g)$ and $(N^n,h)$ be two complete Riemannian manifolds with metrics $g$ and $h$, $\phi\colon M^m \to N^n$ be a smooth map, and $\tau>0$ be a positive constant. The tuple $(M^m,g,\phi,f,\tau)$ is called a \textit{$\tau$-quasi Ricci-harmonic manifold} if there exists a smooth function $f$ on $M$ such that
\begin{equation}\label{1.00}
\begin{cases}
\operatorname{Ric} + \operatorname{Hess} f - \frac{1}{\tau}df\otimes df-\alpha \nabla \phi \otimes \nabla \phi = \lambda g, \\
\bar{\tau}_g \phi =\langle\nabla \phi, \nabla f\rangle.
\end{cases}
\end{equation}
The \textit{$\tau$-quasi Ricci-harmonic manifold} is called \textbf{shrinking}, \textbf{steady} or \textbf{expanding} if $\lambda>0$, $\lambda=0$ or $\lambda<0$, respectively.
\end{definition}

\begin{remark}
If one replaces the standard Ricci curvature $\operatorname{Ric}$ by the Bakry-$\acute{\rm E}$mery Ricci curvature
$$\operatorname{Ric}^d_{f}=\operatorname{Ric}-\frac{1}{d}df\otimes df$$
in Definition 1.1, then a \textit{gradient Ricci-harmonic soliton} becomes a \textit{$\tau$-quasi Ricci-harmonic manifold} upon setting $\tau=d$. 
\end{remark}

We establish the following Liouville-type theorems for gradient shrinking, steady, and expanding Ricci-harmonic solitons.

\begin{theorem}\label{1.1}
Let $(M^m,g,\phi,f)$ be a complete noncompact gradient shrinking Ricci-harmonic soliton and $u$ be a harmonic function on $M^m$. If
\begin{equation*}
\begin{aligned}
R_\phi\geq \frac{m-2}{2} \quad\text{and}\quad \int_M |\nabla u|^2 dv<\infty,
\end{aligned}
\end{equation*}
then $u$ is constant, where $R_\phi:=R-\alpha|\nabla\phi|^2$, $R$ is the scalar curvature of $(M^m,g)$ and $dv$ is the Riemannian volume measure of $(M^m,g)$.

\end{theorem}

\begin{theorem}\label{1.2}
Let $(M^m,g,\phi,f)$ be a complete noncompact gradient steady Ricci-harmonic soliton and $u$ be a harmonic function on $M^m$. If
\begin{equation*}
\begin{aligned}
\int_M |\nabla u|^2 dv<\infty,
\end{aligned}
\end{equation*}
then $u$ is constant.
\end{theorem}

\begin{theorem}\label{1.8}
Let $(M^m,g,\phi,f)$ be a complete noncompact gradient expanding Ricci-harmonic soliton and $u$ be a harmonic function on $M^m$. If
\begin{equation*}
\begin{aligned}
R_\phi\geq -\frac{m-2}{2} \quad\text{and}\quad \int_M |\nabla u|^2 dv<\infty,
\end{aligned}
\end{equation*}
then $u$ is constant.
\end{theorem}

In the K\"ahler setting, we further obtain the Liouville-type results for pluriharmonic functions under weaker integrability assumptions.

\begin{theorem}\label{1.4}
Let $(M^m,g,\phi,f)$ be a complete noncompact gradient K\"ahler Ricci-harmonic soliton and $u$ be a pluriharmonic function on $M^m$ satisfying $\int_M |\nabla u|^p dv<\infty$ for some $1<p\leq2$. Then $u$ is constant if either of the following holds:
\begin{enumerate}
    \item[(i)] $(M^m,g,\phi,f)$ is shrinking,
    \item[(ii)] $(M^m,g,\phi,f)$ is steady,
    \item[(iii)]$(M^m,g,\phi,f)$ is expanding, $R_\phi\geq -\frac{m-2}{2}$, and $\nabla f(o)=0$ at some point $o\in M$.
\end{enumerate}
\end{theorem}

By Wang's result \cite{wang2016ricci}, a nontrivial $\tau$-quasi Ricci-harmonic metric on a complete noncompact manifold can occur only in the cases $\lambda=0$ with $\mu>0$ or $\lambda<0$, where $\mu$ is the constant satisfying
 $$R_\phi + \frac{\tau-1}{\tau}|\nabla f|^2 - (m-\tau)\lambda = \mu e^{\frac{2f}{\tau}}.$$
 In view of this observation, we establish the following Liouville-type theorem.

\begin{theorem}\label{1.3}
Let $(M^m,g,\phi,f,\tau)$ be a complete nontrivial noncompact $\tau$-quasi Ricci-harmonic manifold and let $u$ be an $f$-harmonic function on $M^m$. Then $u$ is constant if either of the following holds:
\begin{enumerate}
    \item[(i)]  $\lambda = 0$, $\tau \in (1,\infty)$, $\mu > 0$ and $\int_M |\nabla u|^p e^{-f} dv< \infty$ for some $p > 1$,
    \item[(ii)] $\lambda < 0$, $\tau > \frac{p^2}{p-1}+1$, $\mu \geq 0$ and $\int_M |\nabla u|^p e^{-f} dv< \infty$ for some $p\geq 2$, or
    \item[(iii)] $-\frac{4(p-1)C_0}{p^2}<\lambda < 0$, $\tau \in (1,\infty)$, $\mu < 0$, $R_\phi-m\lambda\geq \frac{2\tau C_0}{\tau-1}$
    and $\int_M |\nabla u|^p e^{-f} dv< \infty$ for some $p\geq 2$ and positive constant $C_0$ .
\end{enumerate}
\end{theorem}

We also establish several rigidity results for gradient Ricci-harmonic solitons and $\tau$-quasi Ricci-harmonic manifolds:
\begin{theorem}\label{app of shrinking}
Let $(M^m, g, \phi, f)$ be a complete noncompact gradient Ricci-harmonic soliton with
$\operatorname{Ric} \geq - \frac{(m-1)k^2}{1+{d(x,p)}^2} g$. Then $M^m$ is harmonic-Einstein if either of the following conditions holds:
\begin{enumerate}
    \item[(i)] $(M^m, g, \phi, f)$ is shrinking and $R_\phi \geq -C_1 |\nabla f|^2 + m\lambda \geq 0$ for some constant $C_1 < 1$,
    \item[(ii)] $(M^m, g, \phi, f)$ is steady or expanding, $\int_{M \setminus B_p(r)} d(x,p)^{-2} e^{-f} dv< \infty$,
\end{enumerate}
where $k$ is a constant, $B_p(r)$ is a geodesic ball centered at some fixed point $p \in M$ of radius $r$ and $d(x,p)$ is distance from some $p \in M$.
\end{theorem}

\begin{theorem}\label{app of expanding}
Let $(M^m, g, \phi, f)$ be a complete noncompact gradient steady or expanding Ricci-harmonic soliton. Assume that
$\int_M |\nabla f|^p e^{-f} dv< \infty$ for some $p>1$,
then $M^m$ is harmonic-Einstein.
\end{theorem}

\begin{theorem}\label{1.5}
Let $(M^m,g,\phi,f,\tau)$ be a complete noncompact $\tau$-quasi Ricci-harmonic manifold with $\tau \in (1, \infty)$. Assume that $R_\phi$ is constant, $\operatorname{Ric} \geq - \frac{(m-1)k^2}{1+d(x,p)^2} g $ and
\begin{equation*}
\int_{M \setminus B_p(r)} d(x,p)^{-2} e^{-\frac{f}{\tau}} dv< \infty.
\end{equation*}
Then $M^m$ is harmonic-Einstein.
\end{theorem}


\begin{theorem}\label{1.6}
Let $(M^m, g, \phi, f,\tau)$ be a complete noncompact $\tau$-quasi
Ricci-harmonic manifold. Suppose that
$$\int_M |\nabla f|^p e^{-f} dv< \infty$$
for some $p> 1$. Then $M^m$ is harmonic-Einstein if either of the following conditions holds:
\begin{enumerate}
    \item[(i)] $\tau \in (1,2]$ and $R_\phi \leq (m-\frac{\tau}{2})\lambda$,
    \item[(ii)] $\tau \in (2,\infty)$, $ R_\phi \leq (m- \frac{\tau}{2})\lambda + \frac{2-\tau}{2\tau}|\nabla f|^2$ and $|\nabla f|^2\leq\frac{\tau^2\lambda}{2-\tau}$.
\end{enumerate}
\end{theorem}



In Section 2, we prove \(L^p\) Liouville-type theorems for harmonic functions on gradient Ricci-harmonic solitons and obtain several topological results for gradient shrinking Ricci solitons. In Section 3, we study the geometric structure of $\tau$-quasi Ricci-harmonic manifolds and then establish $L^p$ Liouville-type theorems for $f$-harmonic functions. In Section 4, we derive some rigidity results for gradient Ricci-harmonic soliton and $\tau$-quasi Ricci-harmonic manifold.

\section{Liouville-type Theorems of Gradient Ricci-harmonic Solitons}

In this section, we prove that harmonic functions must be constant for gradient shrinking, steady, and expanding Ricci-harmonic solitons under suitable $L^p$ integrability conditions. As applications, we derive that a gradient shrinking K\"ahler Ricci-harmonic soliton has at most one nonparabolic end, and is connected at infinity if $R_\phi$ is bounded above. We will use $C$ or $c$ to denote universal constants.

\subsection{Gradient shrinking Ricci-harmonic solitons}

Let $(M^m,g,\phi,f)$ be a complete gradient shrinking Ricci-harmonic soliton and then from \cite{wu2018scalar} and \cite{yang2012volume}, we have
\begin{equation}\label{2.1}
R_\phi + |\nabla f|^2 - f= 0,
\end{equation}
\begin{equation}\label{shr R}
R_\phi \geq 0,
\end{equation}
\begin{equation}\label{2.4}
|\nabla f| \leq \frac{1}{2}\bigl(r(x)+c\bigr).
\end{equation}
Thus we derive from \eqref{2.1}, \eqref{shr R} and \eqref{2.4} that
\begin{equation}\label{2.300}
\frac{1}{4}\bigl(r(x)-c\bigr)^2 \leq f(x) \leq \frac{1}{4}\bigl(r(x)+c\bigr)^2.
\end{equation}

Now we give the proof of Theorem \ref{1.1}.

\begin{proof}[Proof of Theorem \ref{1.1}.]
Let $\xi:M\to[0,1]$ be a cut-off function satisfying $\xi = 1$ on $B_p(r)$, $\xi = 0$ on $M \setminus B_p(2r)$ and $\left| \nabla \xi \right| \leq \frac{C}{r}$. Rescaling the metric in the gradient shrinking Ricci-harmonic soliton equation \eqref{1.0}, we obtain
\begin{equation}\label{2.9}
\begin{cases}
\operatorname{Ric} + \operatorname{Hess} f - \alpha \nabla \phi \otimes \nabla \phi = \frac{1}{2}g, \\
\bar{\tau}_g \phi = \langle\nabla \phi, \nabla f\rangle.
\end{cases}
\end{equation}
Tracing the first equation yields
\begin{equation}\label{2.5}
R_{\phi} + \Delta f = \frac{m}{2}.
\end{equation}
Then by \eqref{2.9}, \eqref{2.5} and $u$ is a harmonic function, we have
\begin{align*}
\int_M  \operatorname{Ric}(\nabla u, \nabla u) \xi^2 dv
&= \frac{1}{2} \int_M |\nabla u|^2 \xi^2 dv- \int_M  f_{ij} u_i u_j \xi^2 dv+ \alpha \int_M |\nabla\phi(\nabla u)|^2 \xi^2 dv \\
&= \frac{1}{2} \int_M |\nabla u|^2 \xi^2 dv + \int_M f_i u_{ij} u_j \xi^2 dv + \int_M f_i u_i u_j (\xi^2)_j dv + \alpha \int_M |\nabla\phi(\nabla u)|^2 \xi^2 dv \\
&= \frac{1}{2} \int_M (1-\Delta f)|\nabla u|^2 \xi^2 dv - \frac{1}{2} \int_M  \langle \nabla f, \nabla \xi^2 \rangle|\nabla u|^2 dv + \int_M \langle \nabla f, \nabla u \rangle \langle \nabla u, \nabla \xi^2 \rangle dv\\
&\quad + \alpha \int_M |\nabla\phi(\nabla u)|^2 \xi^2 dv\\
&= \frac{1}{2} \int_M \left( R_{\phi} - \frac{m-2}{2} \right) |\nabla u|^2 \xi^2 dv - \frac{1}{2} \int_M \langle \nabla f, \nabla \xi^2 \rangle |\nabla u|^2 dv + \int_M \langle \nabla f, \nabla u \rangle \langle \nabla u, \nabla \xi^2 \rangle dv\\
&\quad + \alpha \int_M |\nabla\phi(\nabla u)|^2 \xi^2 dv,
\end{align*}
Combined with the Bochner formula
\begin{equation}\label{2.13}
\Delta |\nabla u|^2= 2 |\operatorname{Hess} u|^2 + 2 \operatorname{Ric}(\nabla u, \nabla u) + 2 \langle \nabla \Delta u, \nabla u \rangle \geq 2 |\nabla |\nabla u||^2 + 2 \operatorname{Ric}(\nabla u, \nabla u),
\end{equation}
we obtain that
\begin{align*}
&2 \int_M |\nabla |\nabla u||^2 \xi^2 dv + \int_M \left( R_\phi - \frac{m-2}{2} \right) |\nabla u|^2 \xi^2 dv \\
\leq & \int_M \Delta |\nabla u|^2 \xi^2 dv + \int_M \langle \nabla f, \nabla \xi^2 \rangle |\nabla u|^2 dv - 2 \int_M \langle \nabla f, \nabla u \rangle \langle \nabla u, \nabla \xi^2 \rangle dv - 2\alpha \int_M |\nabla\phi(\nabla u)|^2 \xi^2 dv\\
\leq &\int_M |\nabla |\nabla u||^2 \xi^2 dv + 4 \int_M |\nabla u|^2 |\nabla \xi|^2 dv + \int_M \langle \nabla f, \nabla \xi^2 \rangle|\nabla u|^2 dv - 2 \int_M \langle \nabla f, \nabla u \rangle \langle \nabla u, \nabla \xi^2 \rangle dv\\
&- 2\alpha \int_M |\nabla\phi(\nabla u)|^2 \xi^2 dv.
\end{align*}
From \eqref{2.4} we have
\begin{align*}
& \int_M |\nabla |\nabla u||^2 \xi^2 dv + \int_M \left(R_\phi - \frac{m-2}{2} \right) |\nabla u|^2 \xi^2 dv\\
\leq &4 \int_M |\nabla u|^2 |\nabla \xi|^2 dv +\int_M  \langle \nabla f, \nabla \xi^2 \rangle|\nabla u|^2 dv - 2 \int_M \langle \nabla f, \nabla u \rangle \langle \nabla u, \nabla \xi^2 \rangle dv\\
\leq & \frac{C}{r^2} \int_M |\nabla u|^2 dv + C \int_{B_p(2r) \setminus B_p(r)} |\nabla u|^2 dv.
\end{align*}
Let $r \to \infty$, since $R_\phi \geq \frac{m-2}{2} $, $\int_M |\nabla u|^2 dv< \infty$ and $M^m$ has infinite volume from \cite{wu2017volume}, we conclude that $u$ is a constant function.
\end{proof}

\begin{remark}
For the manifold mentioned in Theorem \ref{1.1}, it follows from Theorem 1.2 in \cite{wu2017volume} that it has at most quadratic volume growth. Therefore, $M^m$ is parabolic, and the conclusion of Theorem \ref{1.1} is immediately obtained.
\end{remark}

For the gradient K\"ahler Ricci-harmonic soliton, since $\phi$ is a holomorphic map, i.e. $\partial_{\bar{j}} \phi = 0$. Hence the potential function $f$ satisfies
\begin{equation}\label{2.11}
f_{ij} = f_{\bar{i}\bar{j}} = 0.
\end{equation}
We now turn to the proof of part (i) of Theorem \ref{1.4}, which is restated as Theorem \ref{2.10} below.

\begin{theorem}\label{2.10}
Let $(M^m,g,\phi,f)$ be a complete noncompact gradient shrinking K\"ahler Ricci-harmonic soliton. Assume that $u$ is a pluriharmonic function on $M$ and $\int_M |\nabla u|^p dv< \infty$ for some constant $1< p \leq 2$, then $u$ is a constant function.
\end{theorem}

\begin{proof}
Define
\[
F := \langle \nabla f, \nabla u \rangle = \frac{1}{2} \left( u_i f_{\bar{i}} + u_{\bar{i}} f_i \right),
\]
then from the identity \eqref{2.11}, the proof of Theorem 2.1 in \cite{luo2025lp} and Theorem 3.1 in \cite{munteanu2013gradient}, we have $F \equiv 0$ on $M$. Hence we obtain that
\[
\Delta_f u = \Delta u - \langle \nabla f, \nabla u \rangle = 0.
\]
The Bochner formula implies that
\begin{align*}
\Delta_f |\nabla u|^2 &= 2 |\operatorname{Hess} u|^2 + 2 \operatorname{Ric}_f(\nabla u, \nabla u) + 2 \langle \nabla \Delta_f u, \nabla u \rangle \notag \\
&= 2 |\operatorname{Hess} u|^2 + 2\alpha |\nabla\phi(\nabla u)|^2 + |\nabla u|^2 \notag \\
&\geq 2 |\nabla |\nabla u||^2 + |\nabla u|^2,
\end{align*}
where $\operatorname{Ric}_f := \operatorname{Ric} + \operatorname{Hess} f$ is the Bakry-Émery Ricci tensor.
Combined with
\begin{equation*}
\Delta_f |\nabla u|^2 = 2 |\nabla u| \Delta_f |\nabla u| + 2 |\nabla |\nabla u||^2.
\end{equation*}
We get
\[
\Delta_f |\nabla u| \geq \frac{1}{2}|\nabla u| \geq 0.
\]
From \eqref{2.300}, together with Theorem 1.1 in \cite{pigola2005vanishing} and Theorem 4.2 in \cite{petersen2010classification}, it follows that $u$ is a constant function.
\end{proof}

Observe that once $\Delta_f u =0$ is known, the above proof no longer relies on the K\"ahler assumption. Thus we have the following Liouville-type result for
$f$-harmonic functions.

\begin{corollary}
Let $(M^m,g,\phi,f)$ be a complete noncompact gradient shrinking Ricci-harmonic soliton. Assume that $u$ is an $f$-harmonic function on $M$ and $\int_M |\nabla u|^p dv< \infty$ for some constant $p > 1$, then $u$ is a constant function.
\end{corollary}

Applying Theorem \ref{2.10}, together with the result of Li and Tam \cite{li1992harmonic} that a complete Riemannian manifold with at least two nonparabolic ends admits a nonconstant bounded harmonic function with finite $L^2$-gradient, we obtain the following corollary.

\begin{corollary}\label{cor:2.4}
Let $(M^m,g,\phi,f)$ be a complete noncompact gradient shrinking K\"ahler Ricci-harmonic soliton, then it has at most one nonparabolic end.
\end{corollary}

By the same argument as the proof of Proposition 3.3 in \cite{munteanu2013gradient}, we note that if
\[
R_\phi \leq \beta < \frac{m}{2} - 1
\]
for some constant $\beta$, then all the ends of $M^m$ are nonparabolic. Combining this with Corollary \ref{cor:2.4} yields the following consequence.

\begin{corollary}\label{cor:2.6}
Let $(M^m,g,\phi,f)$ be a complete noncompact gradient shrinking K\"ahler Ricci-harmonic soliton with
\[
R_\phi \leq \beta < \frac{m}{2} - 1
\]
for some constant $\beta$, then it is connected at infinity.
\end{corollary}

\subsection{Gradient steady Ricci-harmonic soliton}

Let $(M^m,g,\phi,f)$ be a gradient steady Ricci-harmonic soliton, that is
\begin{equation}\label{steady eq}
\begin{cases}
\operatorname{Ric} + \operatorname{Hess} f - \alpha \nabla \phi \otimes \nabla \phi = 0, \\
\bar{\tau}_g \phi = \langle\nabla \phi, \nabla f\rangle.
\end{cases}
\end{equation}
Then from \cite{wang2016ricci} and \cite{wu2018scalar} we have
\begin{equation}\label{3.3}
R_\phi + |\nabla f|^2 = \zeta,
\end{equation}
\begin{equation}\label{2.222}
R_\phi \ge 0,
\end{equation}
\begin{equation}\label{trace steady}
R_\phi + \Delta f=0
\end{equation}
for some constant $\zeta > 0$.
From \eqref{3.3} and \eqref{2.222}, we have
\begin{equation}\label{gradient f}
|\nabla f|^2 = \zeta - R_\phi \leq \zeta.
\end{equation}
In order to prove Theorem \ref{1.2}, we first establish the following lemma.
\begin{lemma}\label{steady volume}
Let $(M^m, g, \phi, f)$ be a gradient steady Ricci-harmonic soliton. Then there exist constants $c>0$ and $r_0>0$ such that for any $r \geq r_0$,
\begin{equation*}
\operatorname{Vol}(B_p(r)) \geq cr,
\end{equation*}
where $\operatorname{Vol}(B_p(r))$ denotes the Riemannian volume of $B_p(r)$.
\end{lemma}
\begin{proof}
If $\int_{B_p(r_0)}R_\phi=0$ for every $r_0$, then $R_\phi=0$ on $B_p(r_0)$. From \cite{wang2016ricci} we have
\begin{equation*}
\begin{aligned}
\frac{1}{2} \Delta R_\phi =& \frac{1}{2} \langle\nabla R_\phi, \nabla f\rangle -  \alpha |\bar{\tau}_g\phi|^2 -  \left| \operatorname{Ric}_\phi - \frac{1}{m} R_\phi g \right|^2 - \frac{1}{m} (R_\phi - m\lambda)  R_\phi,
\end{aligned}
\end{equation*}
where $\operatorname{Ric}_\phi := \operatorname{Ric}- \alpha\nabla\phi\otimes \nabla \phi$. Plugging $R_\phi=0$ into the above equation yields that
\[
\begin{cases}
\operatorname{Ric}_\phi = \frac{1}{m} R_\phi g = 0, \\
\bar{\tau}_g\phi = 0,
\end{cases}
\]
so $M^m$ is harmonic Ricci-flat and its volume grows at least linearly from \cite{MR431040}.\\
If $C_2:=\int_{B_p(r_0)}R_\phi >0$, then for any $r\geq r_0$ using \eqref{2.222}, \eqref{trace steady} and \eqref{gradient f}, we have
\begin{equation*}
\begin{aligned}
C_2 \leq \int_{B_p(r)}R_\phi = -\int_{B_p(r)}\Delta f= -\int_{\partial B_p(r)} \frac{\partial f}{\partial n}\leq \int_{\partial B_p(r)} |\nabla f| \leq \sqrt{\zeta}\operatorname{Area}(\partial B_p(r)),
\end{aligned}
\end{equation*}
where $\partial B_p(r)$ is the boundary of $B_p(r)$, $\frac{\partial f}{\partial n}$ denotes the outward normal derivative of $f$ and $\operatorname{Area}(\partial B_p(r))$ denotes the Riemannian area  of $\partial B_p(r)$.\\
Integrating the inequality from $r_0$ to $r$ gives
\begin{equation*}
\begin{aligned}
\operatorname{Vol}(B_p(r))\geq \int_{r_0}^{r}\operatorname{Area}(\partial B_p(s))ds\geq \frac{C_2}{\sqrt{\zeta}}(r-r_0)\geq cr,
\end{aligned}
\end{equation*}
for sufficiently large $r$.
\end{proof}

Now we prove Theorem \ref{1.2}.
\begin{proof}[Proof of Theorem \ref{1.2}.]
Let $\xi$ be the cut-off function as in the proof of Theorem \ref{1.1}, using \eqref{steady eq} and \eqref{trace steady}, we get
\begin{equation*}
\begin{aligned}
\int_M \operatorname{Ric}(\nabla u, \nabla u) \xi^2 dv =&  - \int_M f_{ij} u_i u_j \xi^2 dv + \alpha \int_M |\nabla \phi(\nabla u)|^2 \xi^2 dv\\
=&  \int_M f_i u_{ij} u_j \xi^2 dv + \int_M \langle \nabla f, \nabla u \rangle \langle \nabla u, \nabla \xi^2 \rangle dv + \alpha \int_M |\nabla \phi(\nabla u)|^2 \xi^2 dv\\
=&  -\frac{1}{2} \int_M \Delta f |\nabla u|^2\xi^2 dv - \frac{1}{2} \int_M \langle \nabla f, \nabla \xi^2 \rangle |\nabla u|^2 dv\\
 &+ \int_M \langle \nabla f, \nabla u \rangle \langle \nabla u, \nabla \xi^2 \rangle dv + \alpha \int_M |\nabla \phi(\nabla u)|^2 \xi^2 dv\\
=&  \frac{1}{2} \int_M R_\phi |\nabla u|^2\xi^2 dv - \frac{1}{2} \int_M \langle \nabla f, \nabla \xi^2 \rangle |\nabla u|^2 dv\\
 &+ \int_M \langle \nabla f, \nabla u \rangle \langle \nabla u, \nabla \xi^2 \rangle dv + \alpha \int_M |\nabla \phi(\nabla u)|^2 \xi^2 dv\\
\end{aligned}
\end{equation*}
Combined with the Bochner formula \eqref{2.13}, we obtain that
\begin{equation*}
\begin{aligned}
&\int_M |\nabla|\nabla u||^2\xi^2 dv + \int_M  R_{\phi} |\nabla u|^2 \xi^2 dv\\
\leq & 4 \int_M |\nabla u|^2 |\nabla \xi|^2 dv - 2 \int_M \langle \nabla f, \nabla u \rangle \langle \nabla u, \nabla \xi^2 \rangle dv + \int_M \langle \nabla f, \nabla \xi^2 \rangle |\nabla u|^2 dv\\
\leq &\frac{C}{r^2}\int_{M}|\nabla u|^2 dv +C\int_{B_p(2r) \setminus B_p(r)} |\nabla u|^2 dv.
\end{aligned}
\end{equation*}
Let $r \to \infty$, by Lemma \ref{steady volume}, we know that $M^m$ has infinite volume, combining with $R_\phi \geq 0$ and $\int_M|\nabla u|^2 dv <\infty $, we conclude that $u$ is a constant function.
\end{proof}

We now turn to the proof of part (ii) of Theorem \ref{1.4}, which is restated as Theorem \ref{K steady} below.
\begin{theorem}\label{K steady}
Let $(M^m,g,\phi,f)$ be a complete noncompact gradient steady K\"ahler Ricci-harmonic soliton. Assume that $u$ is a pluriharmonic function on $M$ and $\int_M |\nabla u|^p dv< \infty$ for some constant $1< p \leq 2$, then $u$ is a constant function.
\end{theorem}
\begin{proof}
The case $p=2$ follows directly from Theorem \ref{1.2}. We now prove $1<p<2$. Define $F := \langle \nabla f, \nabla u \rangle = \frac{1}{2} \left( u_i f_{\bar{i}} + u_{\bar{i}} f_i \right)$. By the proof of Theorem 3.1 in \cite{luo2025lp}, we get that
\begin{equation}\label{F=0}
F \equiv 0
\end{equation}
on $M^m$. Let $\xi$ be the cut-off function as in the proof of Theorem \ref{1.1} and $\beta <0$ be a constant, using \eqref{steady eq}, \eqref{trace steady} and \eqref{F=0}, we get
\begin{equation*}
\begin{aligned}
 &\int_M \operatorname{Ric}(\nabla u, \nabla u) \xi^2 (|\nabla u|^2 + \varepsilon)^{\beta} dv\\
=& \int_M f_{i} u_{ij} u_{j} \xi^2 (|\nabla u|^2 + \varepsilon)^{\beta} dv+ \alpha \int_M |\nabla \phi(\nabla u)|^2 \xi^2 (|\nabla u|^2 + \varepsilon)^{\beta} dv\\
=&-\frac{1}{2}\int_M \Delta f u_j u_j \xi^2 (|\nabla u|^2 + \varepsilon)^\beta dv - \frac{1}{2}\int_M f_i u_j u_j (\xi^2)_i (|\nabla u|^2+ \varepsilon)^\beta dv\\
 &- \beta \int_M f_i u_j u_j \xi^2 (|\nabla u|^2 + \varepsilon)^{\beta-1} u_{ki} u_k dv+ \alpha \int_M |\nabla \phi(\nabla u)|^2 \xi^2 (|\nabla u|^2 + \varepsilon)^{\beta} dv\\
=& \frac{1}{2}\int_M  R_\phi u_j u_j \xi^2 (|\nabla u|^2 + \varepsilon)^\beta dv - \frac{1}{2}\int_M f_i u_j u_j (\xi^2)_i (|\nabla u|^2 + \varepsilon)^\beta dv\\
 &- \beta \int_M f_i u_j u_j \xi^2 (|\nabla u|^2 + \varepsilon)^{\beta-1} u_{ki} u_{k} dv+ \alpha \int_M |\nabla \phi(\nabla u)|^2 \xi^2 (|\nabla u|^2 + \varepsilon)^\beta dv
\end{aligned}
\end{equation*}
Combined with the Bochner formula \eqref{2.13}, we obtain that
\[
\begin{aligned}
    &2 \int_M |\nabla |\nabla u||^2 \xi^2 (|\nabla u|^2 + \varepsilon)^\beta dv+ \int_M R_\phi  u_j u_j \xi^2 (|\nabla u|^2 + \varepsilon)^\beta dv\\
\leq& \int_M f_i u_j u_j (\xi^2)_i (|\nabla u|^2 + \varepsilon)^\beta dv + 2\beta \int_M f_i u_j u_j \xi^2 (|\nabla u|^2 + \varepsilon)^{\beta-1} u_{ki} u_{k} dv\\
    & - 2\alpha \int_M |\nabla \phi(\nabla u)|^2 \xi^2 (|\nabla u|^2 + \varepsilon)^\beta dv+ \int_M \Delta |\nabla u|^2 \xi^2 (|\nabla u|^2 + \varepsilon)^\beta dv\\
\leq& \int_M f_i u_j u_j (\xi^2)_i (|\nabla u|^2 + \varepsilon)^\beta  dv + 2\beta \int_M f_i u_j u_j \xi^2 (|\nabla u|^2 + \varepsilon)^{\beta-1} u_{ki} u_{k} dv\\
    & - 4 \int_M \nabla |\nabla u| |\nabla u|\xi\nabla \xi (|\nabla u|^2 + \varepsilon)^\beta dv- 4\beta \int_M |\nabla |\nabla u||^2 \xi^2 (|\nabla u|^2 + \varepsilon)^\beta dv.
\end{aligned}
\]
Choosing $\beta = \frac{p-2}{2}$ and applying the same argument as in the proof of Theorem 4.4 in \cite{luo2025lp}, we get that
\[
(p-1) \int_M |\nabla |\nabla u||^2 |\nabla u|^{p-2} dv+ \int_M R_\phi |\nabla u|^p dv\leq 0.
\]
Since $R_\phi \geq 0$, we have $|\nabla u| = c$. By the hypothesis $\int_M |\nabla u|^p dv< \infty$ and $M^m$ has infinite volume, $c$ must be zero and $u$ is a constant function.
\end{proof}

\subsection{Gradient expanding Ricci-harmonic soliton}

Under the rescaling of the metric $g$, the gradient expanding Ricci-harmonic soliton $(M^m,g,\phi,f)$ yields the system
\begin{equation}\label{4.11}
\begin{cases}
\operatorname{Ric} + \operatorname{Hess} f - \alpha \nabla \phi \otimes \nabla \phi = -\frac{1}{2}g, \\
\bar{\tau}_g \phi =\langle \nabla \phi, \nabla f\rangle.
\end{cases}
\end{equation}
From \cite{wang2016ricci} and \cite{wu2018scalar} we have
\begin{equation}\label{2.133}
R_\phi \ge -\frac{1}{2}m,
\end{equation}
\begin{equation}\label{2.144}
R_\phi+|\nabla f|^2+f=0,
\end{equation}
\begin{gather}\label{4.12}
R_\phi+\Delta f=-\frac{m}{2},
\end{gather}
\begin{equation}\label{2.155}
-\frac{\lambda}{2} r^2 - c r^{\frac{3}{2}} \sqrt{\ln r} \leq \sup_{x \in \partial(B_o(r))} (-f)(x) \leq -\frac{\lambda}{2} r^2 + c r,
\end{equation}
where $c > 0$ is a constant independent of $r$. Combining \eqref{2.133}, \eqref{2.144} and \eqref{2.155}, we have
\begin{equation*}
|\nabla f| \leq C\frac{r}{2}+o(r).
\end{equation*}
In order to prove Theorem \ref{1.8}, we first establish the following lemma.

\begin{lemma}\label{4.13}
Let $(M^m,g,\phi,f)$ be a gradient expanding Ricci-harmonic soliton. Assume that $R_\phi \geq -\delta$ for some constant $\delta > 0$. Then for any fixed point $o \in M$ and $r \geq r_0$,
\[
\operatorname{Vol}(B_o(r)) \geq \operatorname{Vol}(B_o(r_0)) \left( \frac{r + a}{r_0 + a} \right)^{m - 2\delta},
\]
where $a = 2\sqrt{-f(o) + \delta}$.
\end{lemma}

\begin{proof}
From \eqref{2.144} and $R_\phi \geq -\delta$, we have
\[
|\nabla f|^2 = -f - R_\phi \leq -f + \delta,
\]
which leads to
\[
|\nabla f| \leq \sqrt{-f + \delta}.
\]
Consider a minimizing geodesic $\gamma(s)$ from $o \in M$  and let $u(s) = 2\sqrt{-f(\gamma(s)) + \delta}$, then
\[
\left| \frac{du}{ds} \right| = \left| \frac{-1}{\sqrt{-f(\gamma(s)) + \delta}} \frac{d}{ds} f(\gamma(s)) \right|= \left| \frac{-1}{\sqrt{-f(\gamma(s)) + \delta}}  \langle \nabla f, \gamma'(s) \rangle \right|\leq 1.
\]
Hence $u(s)\leq s + a$, where $a = 2\sqrt{-f(o) + \delta}$, which then implies that
\[
\left| \frac{\partial f}{\partial r} \right|(\gamma(s)) \leq \frac{s+a}{2}.
\]
Now by using \eqref{4.12}, we have
\[
\frac{m - 2\delta}{2} \operatorname{Vol}(B_o(r))\leq \frac{m}{2} \operatorname{Vol}(B_o(r)) + \int_{B_o(r)} R_\phi \, dv =\int_{B_0(r)} -\Delta f \, dv \leq \int_{\partial B_0( r)} \left| \frac{\partial f}{\partial r} \right| dA \leq \frac{r + a}{2} \operatorname{Area}(\partial B_o(r)).
\]
Then we get
\[
\frac{m - 2\delta}{2} \operatorname{Vol}(B_o(r)) \leq \frac{r + a}{2} \operatorname{Area}(\partial B_o(r)),
\]
integrating both sides from $r_0$ to $r$, we obtain that
\[
\ln\left( \frac{\operatorname{Vol}(B_o(r))}{\operatorname{Vol}(B_o(r_0))} \right) \geq (m - 2\delta) \ln\left( \frac{r + a}{r_0 + a} \right),
\]
which yields
\[
\operatorname{Vol}(B_o(r)) \geq \operatorname{Vol}(B_o(r_0)) \left( \frac{r + a}{r_0 + a} \right)^{m - 2\delta}.
\]
\end{proof}

Now we prove Theorem \ref{1.8}.
\begin{proof}[Proof of Theorem \ref{1.8}.]
Let $\xi$ be the cut-off function as in the proof of Theorem \ref{1.1}, using \eqref{4.11} and \eqref{4.12} we have
\[
\begin{aligned}
\int_M \operatorname{Ric}(\nabla u, \nabla u) \xi^2 dv =& -\frac{1}{2} \int_M |\nabla u|^2 \xi^2 dv - \int_M f_{ij} u_i u_j \xi^2 dv + \alpha \int_M |\nabla \phi(\nabla u)|^2 \xi^2 dv\\
=& -\frac{1}{2} \int_M |\nabla u|^2 \xi^2 dv + \int_M f_i u_{ij} u_j \xi^2 dv + \int_M \langle \nabla f, \nabla u \rangle \langle \nabla u, \nabla \xi^2 \rangle dv + \alpha \int_M |\nabla \phi(\nabla u)|^2 \xi^2 dv\\
=& -\frac{1}{2} \int_M |\nabla u|^2 \xi^2 dv - \frac{1}{2} \int_M \langle \nabla f, \nabla \xi^2 \rangle |\nabla u|^2 dv -\frac{1}{2} \int_M \Delta f |\nabla u|^2\xi^2 dv\\
 &+ \int_M \langle \nabla f, \nabla u \rangle \langle \nabla u, \nabla \xi^2 \rangle dv + \alpha \int_M |\nabla \phi(\nabla u)|^2 \xi^2 dv\\
=& \frac{1}{2} \int_M \left(R_\phi+\frac{m-2}{2}\right)|\nabla u|^2 \xi^2 dv - \frac{1}{2} \int_M \langle \nabla f, \nabla \xi^2 \rangle |\nabla u|^2 dv \\
 &+ \int_M \langle \nabla f, \nabla u \rangle \langle \nabla u, \nabla \xi^2 \rangle dv + \alpha \int_M |\nabla \phi(\nabla u)|^2 \xi^2 dv.
\end{aligned}
\]
Combined with the Bochner formula \eqref{2.13}, we obtain that
\[
\begin{aligned}
 &\int_M |\nabla|\nabla u||^2\xi^2 dv + \int_M \left( R_{\phi} + \frac{m-2}{2}\right) |\nabla u|^2 \xi^2 dv\\
\leq & 4 \int_M |\nabla u|^2 |\nabla \xi|^2 dv - 2 \int_M \langle \nabla f, \nabla u \rangle \langle \nabla u, \nabla \xi^2 \rangle dv + \int_M \langle \nabla f, \nabla \xi^2 \rangle |\nabla u|^2 dv\\
\leq &\frac{C}{r^2}\int_{M}|\nabla u|^2 dv +C\int_{B_p(2r) \setminus B_p(r)} |\nabla u|^2 dv.
\end{aligned}
\]
Since $R_\phi \geq -\frac{m-2}{2}$, taking the limit $r \to \infty$ yields $|\nabla u| = c$ for some constant $c$. On the other hand, Lemma \ref{4.13} implies that $M^m$ has infinite volume. It then follows from $\int_M |\nabla u|^2 dv < \infty$ that $c$ must be zero, hence $u$ is a constant function.
\end{proof}

The proof of part (iii) of Theorem \ref{1.4} is now in order. We restate it as Theorem \ref{th1.4-2} below.

\begin{theorem}\label{th1.4-2}
Let $(M^m,g,\phi,f)$ be a complete noncompact gradient expanding K\"ahler Ricci-harmonic soliton. Assume that $u$ is a pluriharmonic function on $M$, $R_\phi\geq -\frac{m-2}{2}$, $\int_M |\nabla u|^p dv< \infty$ for some constant $1 < p \leq 2$ and $\nabla f(o) = 0$ at some point $o \in M$, then $u$ is a constant function.
\end{theorem}

\begin{proof}
The case $p=2$ follows directly from Theorem \ref{1.8}. We now assume $1 < p < 2$. Define $F := \langle \nabla f, \nabla u \rangle = \frac{1}{2} \left( u_i f_{\bar{i}} + u_{\bar{i}} f_i \right)$, by the proof of Theorem 4.4 in \cite{luo2025lp}, we get that
\begin{equation}\label{4.14}
F \equiv 0
\end{equation}
on $M^m$. Let $\xi$ be a cut-off function as in the proof of Theorem \ref{1.1} and $\beta <0$ be a constant. By applying the same argument as in the proof of Theorem \ref{K steady} and using \eqref{4.11}, \eqref{4.12} and \eqref{4.14}, we have
\begin{equation*}
\begin{aligned}
 &\int_M \operatorname{Ric}(\nabla u, \nabla u) \xi^2 (|\nabla u|^2 + \varepsilon)^{\beta} dv\\
=& -\frac{1}{2} \int_M |\nabla u|^2 \xi^2 (|\nabla u|^2 + \varepsilon)^{\beta} dv+ \int_M f_{i} u_{ij} u_{j} \xi^2 (|\nabla u|^2 + \varepsilon)^{\beta} dv+ \alpha \int_M |\nabla \phi(\nabla u)|^2 \xi^2 (|\nabla u|^2 + \varepsilon)^{\beta} dv\\
=& \frac{1}{2}\int_M \left( R_\phi + \frac{m-2}{2}\right) u_j u_j \xi^2 (|\nabla u|^2 + \varepsilon)^\beta dv - \frac{1}{2}\int_M f_i u_j u_j (\xi^2)_i (|\nabla u|^2 + \varepsilon)^\beta dv\\
 &- \beta \int_M f_i u_j u_j \xi^2 (|\nabla u|^2 + \varepsilon)^{\beta-1} u_{ki} u_{k} dv+ \alpha \int_M |\nabla \phi(\nabla u)|^2 \xi^2 (|\nabla u|^2 + \varepsilon)^\beta dv
\end{aligned}
\end{equation*}
Combined with the Bochner formula \eqref{2.13}, we get
\[
\begin{aligned}
    &2 \int_M |\nabla |\nabla u||^2 \xi^2 (|\nabla u|^2 + \varepsilon)^\beta dv+ \int_M \left( R_\phi + \frac{m-2}{2} \right) u_j u_j \xi^2 (|\nabla u|^2 + \varepsilon)^\beta dv\\
\leq& \int_M f_i u_j u_j (\xi^2)_i (|\nabla u|^2 + \varepsilon)^\beta dv + 2\beta \int_M f_i u_j u_j \xi^2 (|\nabla u|^2 + \varepsilon)^{\beta-1} u_{ki} u_{k} dv\\
    & - 4 \int_M \nabla |\nabla u| |\nabla u|\xi\nabla \xi (|\nabla u|^2 + \varepsilon)^\beta dv- 4\beta \int_M |\nabla |\nabla u||^2 \xi^2 (|\nabla u|^2 + \varepsilon)^\beta dv.
\end{aligned}
\]
Taking $\beta = \frac{p-2}{2}$ and applying the same argument as in the proof of Theorem 4.4 in \cite{luo2025lp}, we obtain that
\[
(p-1) \int_M |\nabla |\nabla u||^2 |\nabla u|^{p-2} dv+ \int_M \left( R_\phi + \frac{m-2}{2} \right) |\nabla u|^p dv\leq 0.
\]
Hence $|\nabla u| = c$. Since $\int_M |\nabla u|^p dv< \infty$ and $M^m$ has infinite volume, $c$ must be zero and $u$ is a constant function.

\end{proof}

\section{Liouville-type theorems of  $\tau$-quasi Ricci-harmonic manifolds}

This section addresses the $f$-nonparabolicity of complete noncompact $\tau$-quasi Ricci-harmonic manifolds, after which we establish Liouville-type theorems for $f$-harmonic functions under suitable $L^p$-integrability assumptions.

\subsection{Geometric structure of $\tau$-quasi Ricci-harmonic manifolds}
\begin{lemma}\rm{(Theorem 5.3 in \cite{wang2016ricci})}\label{5.0}
Let $(M^m,g,\phi,f,\tau)$ be a complete noncompact nontrivial $\tau$-quasi Ricci-harmonic manifold. Then the potential function $f$  satisfies
\begin{enumerate}
    \item[(i)] if $\lambda=0$ and $\mu>0$, $\frac{\tau-1}{m+\tau-1}\ln r - C \leq \sup\limits_{x\in\partial B_o(r)} (-f)(x) \leq \tau\ln r + C$,
    \item[(ii)] if $\lambda<0$ and $\mu>0$, $\frac{2\tau}{\sqrt{m+5\tau-1}+\sqrt{m+\tau-1}}\sqrt{-\lambda}\,r-C \le \sup\limits_{x\in\partial B_o(r)}(-f)(x) \le \frac{\tau}{\sqrt{\tau-1}}\sqrt{-\lambda}\,r+C$,
    \item[(iii)] if $\lambda<0$ and $\mu=0$, $\frac{\tau}{\sqrt{m+\tau-1}}\sqrt{-\lambda}\,r-C \le \sup\limits_{x\in\partial B_o(r)}(-f)(x) \le \frac{\tau}{\sqrt{\tau-1}}\sqrt{-\lambda}\,r+C$,
    \item[($\romannumeral 4$)] if $\lambda<0$ and $\mu<0$,  $-\frac{\tau}{2}\ln\frac{\tau\lambda}{\mu}\leq \sup\limits_{x\in\partial B_o(r)}(-f)(x)\leq\frac{\tau}{\sqrt{\tau-1}}\sqrt{-\lambda}r+C$,
\end{enumerate}
where $r>1$ , $C>0$ is a constant independent of $r$.
\end{lemma}

\begin{proposition}\label{p3.2}
Let $(M^m,g,\phi,f,\tau)$ be a complete noncompact $\tau$-quasi Ricci-harmonic manifold with $\tau\in(1,\infty)$ and $\lambda=0$, $\mu> 0$ or $\lambda<0$, $\mu\geq 0$. Then $M^m$ is $f$-nonparabolic.
\end{proposition}

\begin{proof}
Define the function $u := e^{-\frac{f}{\tau}}$, then we have
\begin{equation}\label{5.1}
\nabla u = -\frac{u}{\tau}\nabla f,
\end{equation}
\begin{equation}\label{5.2}
\nabla^2 u = -\frac{u}{\tau}\nabla^2 f + \frac{u}{\tau^2} df\otimes df.
\end{equation}
Tracing the first equation in \eqref{1.00} yields
\begin{equation}\label{5.3}
R_\phi + \Delta f - \frac{1}{\tau}|\nabla f|^2 = m\lambda.
\end{equation}
Tracing \eqref{5.2} and using the equation \eqref{5.3} we get
\begin{equation}\label{5.4}
\Delta u = \frac{u}{\tau}\left(R_\phi - m\lambda\right).
\end{equation}
Let $b = \frac{\tau-1}{2} > 0$. Then
\[
\begin{aligned}
\Delta_f u^{-b} &= \Delta u^{-b} - \langle \nabla u^{-b}, \nabla f \rangle = -b u^{-b-1}\Delta u + b(b+1)|\nabla u|^2 u^{-b-2} + b u^{-b-1}\langle \nabla u, \nabla f \rangle.
\end{aligned}
\]
Substituting \eqref{5.1} and \eqref{5.4} into the above equation, we obtain that
\[
\Delta_f u^{-b} = -\frac{b}{\tau} u^{-b}\left(R_\phi - m\lambda\right) - b\left[\tau-(b+1)\right]|\nabla u|^2 u^{-b-2}.
\]
Since $\tau-(b+1) > 0$ and by Theorem 4.7 in \cite{wang2016ricci}, we note that $R_\phi \geq m\lambda$, hence
\[
\Delta_f u^{-b} \leq 0.
\]
By Lemma \ref{5.0}, we can get if $\lambda=0,\ \mu>0$, then
\[
cr^{\frac{\tau-1}{\tau(m+\tau-1)}} \le \sup_{x\in\partial B_o(r)}u(x) \le cr.
\]
If $\lambda<0,\ \mu\ge0$, then
\[
ce^{c'r} \le \sup_{x\in\partial B_o(r)}u(x) \le ce^{c'r},
\]
where $c$ and $c'$ are universal positive constants. Therefore, there exists a positive $f$-superharmonic function $u^{-b}$ such that
\[
\liminf_{x\to\infty} u^{-b}(x)=0.
\]
From Li-Tam theorem \cite{li1992harmonic}, we obtain that $M^m$ is $f$-nonparabolic.
\end{proof}

\begin{remark}\label{r3.3}
In the case $\lambda=0$ and $\tau\in(1,\infty)$. If $R_\phi$ is constant, then $M^m$ is harmonic Ricci-flat. Since from\cite{wang2016ricci} we have
\begin{equation}\label{5.10}
\begin{aligned}
\frac{1}{2} \Delta R_\phi =& \frac{\tau+2}{2\tau} \langle\nabla R_\phi, \nabla f\rangle - \frac{\tau-1}{\tau} \alpha |\bar{\tau}_g\phi|^2 - \frac{\tau-1}{\tau} \left| \operatorname{Ric}_\phi - \frac{1}{m} R_\phi g \right|^2 \\
&- \frac{m+\tau-1}{m\tau} (R_\phi - m\lambda) \left( R_\phi - \frac{m(m-1)}{m+\tau-1} \lambda \right),
\end{aligned}
\end{equation}
Plugging $\lambda=0$ in the above equation yields that
\[
\begin{cases}
\operatorname{Ric}_\phi = \frac{1}{m} R_\phi g = 0, \\
\bar{\tau}_g\phi = 0.
\end{cases}
\]
\end{remark}

\begin{remark}\label{r3.4}
In the case $\lambda=0$, $\tau\in(1,\infty)$ and $\mu> 0$. Proposition \ref{p3.2} together with Theorem 2.5 in \cite{Li2002} implies that $M^m$ has at least one $f$-nonparabolic end. Moreover, since $\operatorname{Ric}_f \geq0$ in this case, by applying Lemma 4.1 in \cite{Munteanu2011}, we deduce that $M^m$ has only one $f$-nonparabolic end.
\end{remark}

Applying Proposition \ref{p3.2} and arguing in the proof of Theorem 5 in \cite{batista2020remarks}, we obtain the following corollary.

\begin{corollary}\label{cor3.4}
Let $(M^m,g,\phi,f,\tau)$ be a complete noncompact $\tau$-quasi Ricc-harmonic manifold with $\tau\in(1,\infty)$ and $\lambda=0$, $\mu>0$ or $\lambda<0$, $\mu\ge0$. Then there exist positive constants $C$ and $r_0$ such that for any $r\ge r_0$
\begin{equation*}
\operatorname{Vol}_f(B_p(r)) \ge C r^2,
\end{equation*}
where $\operatorname{Vol}_f(B_p(r)) := \int_{B_p(r)} e^{-f} dv$ denotes the weighted volume of the $B_p(r)$.
\end{corollary}


The following proposition shows that when $\lambda<0$ and $\mu<0$, the manifold is either
$f$-nonparabolic or harmonic-Einstein.

\begin{proposition}\label{p3.5}
Let $(M^m,g,\phi,f,\tau)$ be a complete noncompact $\tau$-quasi Ricci-harmonic manifold with $\lambda<0$, $\tau\in(1,\infty)$ and $\mu<0$. Then $M^m$ is $f$-nonparabolic or harmonic-Einstein.
\end{proposition}

\begin{proof}
Let $u = e^{-\frac{f}{\tau}}$ and $b=\frac{\tau-1}{2}>0$, then we have
\begin{equation}\label{p}
\begin{aligned}
\Delta_f u^{-b} &= -\frac{b}{\tau} u^{-b}\left(R_\phi - m\lambda\right) - b\left[\tau-(b+1)\right]|\nabla u|^2 u^{-b-2} \\
&= -\frac{\tau-1}{2\tau} u^{-b}\left(R_\phi - m\lambda\right) - \frac{(\tau-1)^2}{4} |\nabla u|^2 u^{-b-2} \\
&\le -\frac{\tau-1}{2\tau} u^{-b}\left(R_\phi - m\lambda\right).
\end{aligned}
\end{equation}
By Proposition 1.1 in \cite{li2006weighted}, \eqref{p} yields the following weighted Poincar$\acute{\rm e}$ inequality
\begin{equation}\label{poincar}
\begin{aligned}
\int_M \frac{\tau-1}{2\tau} \left(R_\phi - m\lambda\right) \gamma^2 e^{-f} dv \le \int_M |\nabla\gamma|^2 e^{-f} dv
\end{aligned}
\end{equation}
for any compactly supported smooth function $\gamma \in C_0^\infty(M)$. If $R_\phi - m\lambda \neq 0$, then Corollary 1.4 in \cite{li2006weighted} implies that $M^m$ is $f$-nonparabolic. If $R_\phi - m\lambda = 0$, it follows from \eqref{5.10} that
\[
\operatorname{Ric}_\phi - \frac{1}{m} R_\phi g = 0,
\]
and
\[
\bar{\tau}_g\phi = 0,
\]
which implies that $M^m$ is a harmonic-Einstein.
\end{proof}

\subsection{Liouville-type theorems of $\tau$-quasi Ricci-harmonic manifolds}
\ \

We first prove the part (i) of Theorem \ref{1.3}, which is restated as Theorem \ref{t3.60} below.

\begin{theorem}\label{t3.60}
Let $(M^m,g,\phi,f,\tau)$ be a complete noncompact $\tau$-quasi Ricci-harmonic manifold with $\lambda = 0$, $\tau \in (1,\infty)$ and $\mu > 0$. Assume that $u$ is an $f$-harmonic function on $M^m$ and $\int_M |\nabla u|^p e^{-f} dv< \infty$ for some constant $p > 1$, then $u$ is a constant function.
\end{theorem}

\begin{proof}
When $\lambda=0$, the $\tau$-quasi Ricci-harmonic equation \eqref{1.00} reduces to
\[
\begin{cases}
\operatorname{Ric} + \operatorname{Hess} f -\frac{1}{\tau}df\otimes df- \alpha \nabla \phi \otimes \nabla \phi = 0, \\
\bar{\tau}_g \phi = \langle\nabla \phi , \nabla f\rangle.
\end{cases}
\]
Then $\operatorname{Ric}_f:=\operatorname{Ric} + \operatorname{Hess} f= \frac{1}{\tau}df\otimes df+\alpha \nabla \phi \otimes \nabla \phi \geq 0$. Applying the Bochner formula, we obtain
\begin{align*}
\Delta_f |\nabla u|^2
&= 2 |\operatorname{Hess} u|^2 + 2 \operatorname{Ric}_f(\nabla u, \nabla u) + 2 \langle \nabla \Delta_f u, \nabla u \rangle \\
&= 2 |\operatorname{Hess} u|^2 + 2 \operatorname{Ric}_f(\nabla u, \nabla u) \\
&\geq 2 |\nabla |\nabla u||^2.
\end{align*}
Together with the identity $\Delta_f |\nabla u|^2=2|\nabla u|\Delta_f|\nabla u|+2 |\nabla |\nabla u||^2$, we have $\Delta_f|\nabla u| \geq 0$. Since $\int_M |\nabla u|^p e^{-f} < \infty$, Theorem 1.1 in \cite{pigola2005vanishing} yields that $\left|\nabla u\right|=c$. On the other hand, Corollary \ref{cor3.4} gives $\operatorname{Vol}_f(M)=\infty$, which leads to $c=0$, hence $u$ is a constant function.
\end{proof}

When $\lambda=0$, the $\tau$-Bakry-$\acute{\rm E}$mery Ricci curvature satisfies
$$\operatorname{Ric}_{f,\tau}:=\operatorname{Ric} + \operatorname{Hess} f -\frac{1}{\tau}df\otimes df = \alpha \nabla \phi \otimes \nabla \phi \geq 0.$$
Then by applying Theorem 1.3 in \cite{Li2005}, we obtain the following result for $f$-harmonic functions.

\begin{theorem}\label{p3.7}
Let $(M^m,g,\phi,f,\tau)$ be a complete noncompact $\tau$-quasi Ricci-harmonic manifold with $\lambda = 0$, $\tau \in (1,\infty)$ and $\mu > 0$. Assume that $u$ is a positive $f$-harmonic function on $M^m$, then $u$ is a constant function.
\end{theorem}

From Theorem 2.1 in \cite{li1992harmonic}, we know that the number of ends is bounded by the dimension of the positive harmonic functions. Then by Theorem \ref{p3.7} and Remark \ref{r3.4}, we conclude that $M^m$ has exactly one end, which yields the following corollary.

\begin{corollary}
Let $(M^m,g,\phi,f,\tau)$ be a complete noncompact $\tau$-quasi Ricci-harmonic manifold with $\lambda = 0$, $\tau \in (1,\infty)$ and $\mu > 0$. Then $M^m$ is connected at infinity.
\end{corollary}

We now turn to the proof of part (ii) of Theorem \ref{1.3}, which is restated as Theorem \ref{second liouville} below.
\begin{theorem}\label{second liouville}
Let $(M^m,g,\phi,f,\tau)$ be a complete noncompact $\tau$-quasi Ricci-harmonic manifold with $\lambda < 0$, $\mu \geq 0$. Assume that  $u$ is an $f$-harmonic function, $\tau > \frac{p^2}{p-1}+1$ and $\int_M |\nabla u|^p e^{-f} dv < \infty$ for some constant $p \geq 2$, then $u$ is a constant function.
\end{theorem}
\begin{proof}
The Bochner formula implies that
\begin{align*}
\frac{1}{2}\Delta_f |\nabla u|^2
&= |\operatorname{Hess} u|^2 +  \operatorname{Ric}_f(\nabla u, \nabla u) +  \langle \nabla \Delta_f u, \nabla u \rangle \\
&= |\operatorname{Hess} u|^2 + \frac{1}{\tau} |df(\nabla u)|^2 + \alpha |\nabla \phi(\nabla u)|^2 + \lambda |\nabla u|^2\\
&\geq |\nabla |\nabla u||^2 + \lambda |\nabla u|^2.
\end{align*}
Let $\xi$ be the cut-off function defined in the proof of Theorem \ref{1.1}, then we have
\begin{align*}
     &\int_M \xi^2 |\nabla u|^{p-2} |\nabla|\nabla u||^2 e^{-f} dv + \lambda \int_M \xi^2 |\nabla u|^p e^{-f} dv \\
\leq & \frac{1}{2}\int_M \xi^2 |\nabla u|^{p-2} \Delta_f |\nabla u|^2 e^{-f} dv\\
= &-2\int_M \xi \nabla \xi |\nabla u|^{p-2}\nabla u \nabla|\nabla u| e^{-f} dv - (p-2) \int_M \xi^2 |\nabla u|^{p-2} |\nabla|\nabla u||^2 e^{-f} dv\\
\leq & \delta \int_M \xi^2 |\nabla u|^{p-2} |\nabla|\nabla u||^2 e^{-f} dv + \frac{1}{\delta} \int_M |\nabla \xi|^2 |\nabla u|^p e^{-f} dv \\
 &- (p-2) \int_M \xi^2 |\nabla u|^{p-2} |\nabla|\nabla u||^2 e^{-f} dv,
\end{align*}
where $0< \delta <1$ is a positive constant. Hence
\begin{equation}\label{3.700}
\begin{aligned}
\int_M \xi^2 |\nabla u|^{p-2} |\nabla|\nabla u||^2 e^{-f} dv \leq \frac{1}{\delta (p-1-\delta)}\int_M |\nabla \xi|^2 |\nabla u|^p e^{-f} dv + \frac{-\lambda}{p-1-\delta} \int_M \xi^2 |\nabla u|^p e^{-f} dv.
\end{aligned}
\end{equation}
Define the bottom of the $L_f^2$-spectrum as
\begin{align*}
\lambda_f(M) := \inf_{\gamma \in C_0^\infty(M)} \frac{\int_M |\nabla \gamma|^2 e^{-f} \, dv}{\int_M \gamma^2 e^{-f} \, dv}.
\end{align*}
Combined with \eqref{3.700}, we obtain
\begin{align*}
\lambda_f(M) \int_M \xi^2 |\nabla u|^p e^{-f} dv &\leq \int_M |\nabla(\xi|\nabla u|^\frac{p}{2})|^2 e^{-f} dv\\
&\leq (1+\frac{1}{\theta})\int_M |\nabla \xi|^2 |\nabla u|^p e^{-f} dv + (\frac{p^2}{4} +\theta)
\int_M \xi^2 |\nabla u|^{p-2} |\nabla|\nabla u||^2 e^{-f} dv\\
&\leq C \int_M |\nabla \xi|^2 |\nabla u|^p e^{-f} dv + \left(\frac{p^2}{4} +\theta\right) \frac{-\lambda}{(p-1-\delta)} \int_M \xi^2 |\nabla u|^p e^{-f} dv,
\end{align*}
where $\theta$ is a positive constant.
This implies that
\begin{align*}
\left(\lambda_f(M) + (\frac{p^2}{4} +\theta) \frac{
\lambda}{p-1-\delta}\right)
\int_M \xi^2 |\nabla u|^p e^{-f} dv \leq\frac{C}{r^2} \int_{B_p(2r) \setminus B_p(r)} |\nabla u|^p e^{-f} dv.
\end{align*}
Choose sufficiently small $\delta$ and $\theta$, since $\tau > \frac{p^2}{p-1}+1$, from Theorem 6.3 in \cite{wang2016ricci}, we have
\begin{align*}
\lambda_f(M) + (\frac{p^2}{4} +\theta) \frac{\lambda}{(p-1-\delta)} \geq-\frac{\tau-1}{4} \lambda + (\frac{p^2}{4} +\theta) \frac{\lambda}{(p-1-\delta)}> 0,
\end{align*}
Let $r \to \infty$, since $\int_M |\nabla u|^p e^{-f} dv< \infty$, we obtain that $|\nabla u|=0$ and hence $u$ is constant.
\end{proof}

The proof of part (iii) in Theorem \ref{1.3} is now in order, we restate it below as Theorem \ref{third liouville}.

\begin{theorem}\label{third liouville}
Let $(M^m,g,\phi,f,\tau)$ be a complete noncompact $\tau$-quasi Ricci-harmonic manifold with $\lambda < 0$, $\tau \in (1,\infty)$ and $\mu < 0$. Assume that  $u$ is an $f$-harmonic function, $\int_M |\nabla u|^p e^{-f} dv< \infty$ for some $p\geq 2$ and
\begin{equation}\label{3.5}
\begin{aligned}
-\frac{p^2}{4(p-1)} \lambda <C_0\leq \frac{\tau-1}{2\tau}(R_\phi -m\lambda)
\end{aligned}
\end{equation}
for some constant $C_0$, then $u$ is a constant function.
\end{theorem}

\begin{proof}
From \eqref{poincar} and the assumption \eqref{3.5}, we have
\begin{align*}
C_0\int_M \gamma^2 e^{-f} dv \leq \int_M \frac{\tau-1}{2\tau} \left(R_\phi - m\lambda\right) \gamma^2 e^{-f} dv \leq \int_M |\nabla\gamma|^2 e^{-f} dv
\end{align*}
for $\gamma \in C_0^\infty(M)$. Set $\gamma = \xi |\nabla u|^\frac{p}{2}$, where $\xi$ is the cut-off function defined in the proof of Theorem \ref{1.1}. Following the argument in the proof of Theorem \ref{second liouville}, we get
\begin{align*}
C_0 \int_M \xi^2 |\nabla u|^p e^{-f} dv &\leq \int_M |\nabla(\xi|\nabla u|^\frac{p}{2})|^2 e^{-f} dv\\
&\leq C \int_M |\nabla \xi|^2 |\nabla u|^p e^{-f} dv + \left(\frac{p^2}{4} +\theta\right) \frac{-\lambda}{(p-1-\delta)} \int_M \xi^2 |\nabla u|^p e^{-f} dv.
\end{align*}
Which implies that
\begin{align*}
\left(C_0 + (\frac{p^2}{4} +\theta) \frac{
\lambda}{p-1-\delta}\right)
\int_M \xi^2 |\nabla u|^p e^{-f} dv \leq\frac{C}{r^2} \int_{B_p(2r) \setminus Bp(r)} |\nabla u|^p e^{-f} dv.
\end{align*}
Choosing sufficiently small $\delta$ and $\theta$, by the hypothesis $-\frac{p^2}{4(p-1)} \lambda <C_0$, we have
\begin{align*}
C_0 + (\frac{p^2}{4} +\theta) \frac{
\lambda}{p-1-\delta} >0.
\end{align*}
Let $r \to \infty$, since $\int_M |\nabla u|^p e^{-f} dv< \infty$, we have $|\nabla u|=0$ and then $u$ is constant.
\end{proof}

\begin{remark}
This result extend Wang's $L^2$ Liouville-type theorem \cite{Wang2016} to the $L^p$ setting for $p\geq 2$. In particular, setting $p=2$ and applying Propositions \ref{p3.2}, \ref{p3.5}, and the Li-Tam criterion \cite{li1992harmonic}, our theorem implies the same topological rigidity result as in \cite{Wang2016}.
\end{remark}

\section{Rigidity results of Ricci-harmonic metrics}

In this section, we establish rigidity results showing that gradient Ricci-harmonic solitons and
$\tau$-quasi Ricci-harmonic manifolds are necessarily harmonic-Einstein under suitable curvature conditions. We begin with the proof of Theorem \ref{app of shrinking}.

\begin{proof}[Proof of Theorem \ref{app of shrinking}.]
 Let $\omega :=e^{-f}$, a direct computation yields
\begin{equation}\label{4.20}
\nabla^2 \omega = -\omega\nabla^2f + \omega df\otimes df.
\end{equation}
Tracing the first equation in \eqref{1.0} yields
\begin{equation}\label{4.30}
R_\phi + \Delta f = m\lambda.
\end{equation}
Tracing \eqref{4.20} and using the equation \eqref{4.30} we obtain
\begin{equation}\label{4.40}
\Delta \omega =  \omega(R_\phi -m\lambda) + \omega|\nabla f|^2.
\end{equation}
If $(M^m, g, \phi, f)$ is steady or expanding, it is known from \cite{wang2016ricci} that $R_\phi \geq m\lambda$. Substituting this into \eqref{4.40} gives $\Delta \omega \geq \omega |\nabla f|^2 \geq 0$.
If $(M^m, g, \phi, f)$ is shrinking, the condition $R_\phi \geq -C_1 |\nabla f|^2 + m\lambda \geq 0$ implies that $\Delta \omega \geq (1-C_1) \omega |\nabla f|^2\geq 0$.
Since $\operatorname{Ric} \geq -(m-1) \frac{k^2}{1+d(x,p)^2} g$, by Theorem 2.1 in \cite{bianchi2018laplacian}, there exists a cut-off function $\xi_r \in C_0^\infty(B_p(2r))$ satisfying
\[
\begin{cases}
0 \leq \xi_r \leq 1 & \text{in } B_p(2r), \\
\xi_r = 1 & \text{in } B_p(r), \\
|\nabla \xi_r|^2 \leq \frac{C}{r^2} & \text{in } B_p(2r), \\
\Delta \xi_r \leq \frac{C}{r^2} & \text{in} B_p(2r),
\end{cases}
\]
where $C>0$ is independent of $r$. Then we have
\begin{align*}
0 \leq \int_{B_p(2r)} \xi_r \Delta \omega = -\int_{B_p(2r)} \langle\nabla \xi_r , \nabla \omega\rangle
= \int_{B_p(2r)} \omega \Delta \xi_r &\leq \int_{B_p(2r) \setminus B_p(r)} \frac{C}{r^2} \omega.
\end{align*}
For the steady or expanding case, the assumption $\int_{M \setminus B_p(r)} d(x,p)^{-2} e^{-f} dv< \infty$ implies $\Delta \omega = 0$ as $r \to \infty$, which implies that $f$ is constant and $M^m$ is harmonic-Einstein. For the shrinking case, we note from \cite{yang2012volume} that gradient shrinking Ricci-harmonic soliton has at most Euclidean volume growth, combined with the lower bound in \eqref{2.300}, we get $\int_{M \setminus B_p(r)} d(x,p)^{-2} e^{-f} dv< \infty$. This completes the proof.
\end{proof}

Next, we prove Theorem \ref{app of expanding}, which deals with the steady and expanding case.
\begin{proof}[Proof of Theorem \ref{app of expanding}.]
A direct computation yields
\begin{equation}\label{4.1}
2(\operatorname{div}\ \operatorname{Hess}f)(\nabla f) =
\frac{1}{2}\Delta|\nabla f|^2 - |\operatorname{Hess}f|^2 +
\operatorname{Ric}(\nabla f, \nabla f) + \langle \nabla f, \nabla\Delta
f\rangle.
\end{equation}
Taking the divergence of the first equation in \eqref{1.0} and using the
second Bianchi identity, we obtain
\begin{equation*}
\operatorname{div}\ \operatorname{Hess} f = -\frac{1}{2} \nabla R + \alpha(\bar{\tau}_g\phi \nabla \phi) + \alpha
\nabla_{\nabla \phi}\nabla \phi,
\end{equation*}
which implies
\begin{align*}
2(\operatorname{div}\ \operatorname{Hess}f)(\nabla f) = -\langle
\nabla R, \nabla f\rangle +  2\alpha(\bar{\tau}_g\phi)^2 + \alpha\nabla
|\nabla\phi|^2(\nabla f).
\end{align*}
Taking the gradient of \eqref{4.30} yields
\begin{align*}
\nabla R + \nabla \Delta f - \alpha \nabla|\nabla\phi|^2=0.
\end{align*}
Substituting the above equation into \eqref{4.1}, we get
\begin{align*}
\frac{1}{2}\Delta|\nabla f|^2 &= \langle\nabla\Delta f - \alpha \nabla|\nabla\phi|^2, \nabla
f\rangle + |\operatorname{Hess}f|^2 - \operatorname{Ric}(\nabla f, \nabla f) -
\langle \nabla f, \nabla\Delta f\rangle \\
&\quad + 2\alpha(\bar{\tau}_g\phi)^2 + \alpha\nabla
|\nabla\phi|^2(\nabla f) \\
&= |\operatorname{Hess}f|^2 - \operatorname{Ric}(\nabla f, \nabla f) + 2\alpha |\nabla\phi ( \nabla
f)|^2.
\end{align*}
Combining with the first equation in \eqref{1.0} and $\lambda \leq 0$, we obtain
\begin{equation}\label{identity1}
\begin{aligned}
\Delta_f|\nabla f|^2 &= \Delta |\nabla f|^2 - \langle \nabla f , \nabla
|\nabla f|^2 \rangle  = \Delta |\nabla f|^2 - 2
\operatorname{Hess}f(\nabla f, \nabla f)\\
&= 2|\operatorname{Hess}f|^2 - 2\operatorname{Ric}(\nabla f, \nabla f)
-2 \operatorname{Hess}f(\nabla f, \nabla f) + 4\alpha |\nabla\phi ( \nabla f)|^2\\
&= 2|\operatorname{Hess}f|^2 - 2\lambda |\nabla f|^2  + 2\alpha |\nabla\phi ( \nabla f)|^2\\
& \geq 2|\nabla|\nabla f||^2.
\end{aligned}
\end{equation}
Combining with the identity $\Delta_f |\nabla f|^2=2|\nabla f|\Delta_f|\nabla f|+2 |\nabla |\nabla f||^2$, we have $\Delta_f|\nabla f| \geq 0$. Since $\int_M |\nabla f|^p e^{-f} dv< \infty$, Theorem 1.1 in \cite{pigola2005vanishing} and \eqref{identity1} yields $\left|\nabla f\right|=0$, then $f$ is constant and $M^m$ is harmonic-Einstein.
\end{proof}

For the $\tau$-quasi Ricci-harmonic case, we first prove Theorem \ref{1.5}.
\begin{proof}[Proof of Theorem \ref{1.5}.]
For the case $\lambda =0$, the conclusion follows directly from  Remark \ref{r3.3}. We now prove the case of $\lambda <0$. Let $u= e^{-\frac{f}{\tau}}$, since $R_\phi \geq m\lambda$, from \eqref{5.4} we have
\begin{equation}\label{4.66}
\begin{aligned}
\Delta u = \frac{1}{\tau} \left( R_\phi - m\lambda \right) u \geq 0.
\end{aligned}
\end{equation}
This implies that $u$ is a nonnegative subharmonic function. Since $\operatorname{Ric} \geq -(m-1) \frac{k^2}{1+d(x,p)^2} g$, applying the same argument as in the proof of Theorem \ref{app of shrinking}, we have $\Delta u=0$, that is, $R_\phi=m\lambda$. Plugging this into \eqref{5.10} immediately shows that $M^m$ is harmonic-Einstein.
\end{proof}

\begin{remark}
For the complete noncompact $\tau$-quasi Ricci-harmonic manifold, if $R_\phi$ is constant and $u=e^{-\frac{f}{\tau}} \in L^p(M)$ for some $p > 1$,  by the classical Yau's  Liouville theorem in \cite{Yau} and \eqref{4.66},  $u$ must be constant on $M^m$, hence $f$ is constant and $M^m$ is harmonic-Einstein.
\end{remark}
Finally, we give the proof of Theorem \ref{1.6}.

\begin{proof}[Proof of Theorem \ref{1.6}.]
Following the proof of Theorem \ref{app of expanding}, we obtain
\begin{equation*}
\operatorname{div}\ \operatorname{Hess} f = -\frac{1}{2} \nabla R +
\frac{1}{\tau} \Delta f \nabla f + \frac{1}{\tau} (\nabla_{\nabla
f}\nabla f) + \alpha(\bar{\tau}_g\phi \nabla \phi) + \alpha
\nabla_{\nabla \phi}\nabla \phi,
\end{equation*}
which implies
\begin{equation*}
\begin{aligned}
2(\operatorname{div}\ \operatorname{Hess}f)(\nabla f) &= -\langle
\nabla R, \nabla f\rangle + \frac{2}{\tau}\Delta f |\nabla f|^2 +
\frac{2}{\tau}\operatorname{Hess}f(\nabla f, \nabla f) \\
&\quad + 2\alpha(\bar{\tau}_g\phi)^2 + \alpha\nabla
|\nabla\phi|^2(\nabla f).
\end{aligned}
\end{equation*}
Taking the gradient of \eqref{5.3} yields
\begin{equation*}
\nabla R + \nabla\Delta f - \frac{1}{\tau}\nabla|\nabla f|^2 - \alpha
\nabla|\nabla\phi|^2 = 0.
\end{equation*}
Substituting the above identity into \eqref{4.1}, we obtain
\begin{equation*}
\begin{aligned}
\frac{1}{2}\Delta|\nabla f|^2 &= \langle\nabla\Delta f -
\frac{1}{\tau}\nabla|\nabla f|^2 - \alpha \nabla|\nabla\phi|^2, \nabla
f\rangle + \frac{2}{\tau}\Delta f |\nabla f|^2 \\
&\quad + \frac{2}{\tau}\operatorname{Hess}f(\nabla f, \nabla f) +
|\operatorname{Hess}f|^2 - \operatorname{Ric}(\nabla f, \nabla f) -
\langle \nabla f, \nabla\Delta f\rangle \\
&\quad + 2\alpha(\bar{\tau}_g\phi)^2 + \alpha\nabla
|\nabla\phi|^2(\nabla f) \\
&= |\operatorname{Hess}f|^2 - \operatorname{Ric}(\nabla f, \nabla f) +
\frac{2}{\tau}|\nabla f|^2 \Delta f + 2\alpha |\nabla\phi ( \nabla
f)|^2.
\end{aligned}
\end{equation*}
Combining the first equation in \eqref{1.00} and using
\eqref{5.3}, we have
\begin{equation*}
\begin{aligned}
\Delta_f|\nabla f|^2 &= \Delta |\nabla f|^2 - \langle \nabla f , \nabla
|\nabla f|^2 \rangle  = \Delta |\nabla f|^2 - 2
\operatorname{Hess}f(\nabla f, \nabla f)\\
&= 2|\operatorname{Hess}f|^2 - 2\operatorname{Ric}(\nabla f, \nabla f)
-2 \operatorname{Hess}f(\nabla f, \nabla f) + \frac{4}{\tau}|\nabla
f|^2\Delta f + 4\alpha |\nabla\phi ( \nabla f)|^2\\
&= 2|\operatorname{Hess}f|^2 - 2\lambda |\nabla f|^2 - \frac{2}{\tau}|\nabla f|^4 +
\frac{4}{\tau }|\nabla f|^2(\frac{1}{\tau}|\nabla f|^2 + m\lambda - R_\phi) + 2\alpha |\nabla\phi ( \nabla
f)|^2\\
&\geq 2|\nabla|\nabla f||^2 + |\nabla f|^2(\frac{4-2\tau}{\tau^2}|\nabla f|^2 -2\lambda + \frac{4m\lambda}{\tau} - \frac{4}{\tau} R_\phi).
\end{aligned}
\end{equation*}
If $\tau \in (1,2]$ and $R_\phi \leq m\lambda-\frac{\tau}{2}\lambda$, we get $\Delta_f|\nabla f|^2 \geq 2|\nabla|\nabla f||^2$. Combined
with the identity $\Delta_f |\nabla f|^2=2|\nabla f|\Delta_f|\nabla f|+2 |\nabla |\nabla f||^2$ yields $\Delta_f|\nabla f| \geq 0$. Since $\int_M |\nabla f|^p e^{-f} dv< \infty$, Theorem 1.1 in \cite{pigola2005vanishing} yields that $\left|\nabla f\right|=0$, hence $f$ is constant and $M^m$ is harmonic-Einstein. If $\tau \in (2,\infty)$ and $R_\phi \leq m\lambda - \frac{\tau}{2}\lambda + \frac{2-\tau}{2\tau}|\nabla f|^2$, we also get $\Delta_f|\nabla f|^2 \geq 2|\nabla|\nabla f||^2$, which consequently implies that $M^m$ is harmonic-Einstein.
\end{proof}

\end{document}